\documentclass[11pt]{article}
\usepackage{amssymb}
\usepackage{amsmath}
\usepackage{amsfonts}
\usepackage{graphics}

\newcounter{theorem}
\newtheorem{theo}[theorem]{Theorem}%
\newtheorem{prop}[theorem]{Proposition}%
\newtheorem{lemm}[theorem]{Lemma}%
\newtheorem{coro}[theorem]{Corollary}%
\newenvironment{demo}{\trivlist\item[\hskip \labelsep{\rm Proof.}\enskip]}%

\def\cc{{\mathcal C}}

\def\fc{{\mathcal F}}
\def\gc{{\mathcal G}}

\def\mc{{\mathcal M}}

\def\zc{{\mathcal Z}}

\def\eef{\mathbb{E}}
\def\ppf{\mathbb{P}}

\def\R{\mathbb{R}}
\def\rrf{\mathbb{R}}
\def\wwf{\mathbb{W}}
\def\zzf{\mathbb{Z}}
\def\nnf{\mathbb{N}}
\def\d{\mathrm{d}}
\def\1{\mathbf{1}}
\def\ep{\varepsilon}

\begin{document}

\title{Selecting Brownian local maxima using slopes}
\author{Christophe Leuridan}
\maketitle
\vskip 1cm

\begin{abstract}
  Given a two-sided Brownian motion $(B_t)_{t \in \rrf}$ and $\mu>0$, $\nu>0$,
  we introduce the drifted processes defined by $B^\mu_t := B_t+\mu t$ and
  $B^{-\nu}_t := B_t-\nu t$ and the random set
  $$\mc^{\mu,\nu} := \big\{t \in \rrf :
  \big(\forall s < t,~B^\mu_s < B^\mu_t\big) \text{ and }
  \big(\forall s > t,~B^{-\nu}_s < B^{-\nu}_t\big)\big\}.$$
  Almost surely, $B$ has a local maximum at every time in $\mc^{\mu,\nu}$.
  We prove that $\mc^{\mu,\nu}$ is a stationary renewal process
  and determine its distribution. Abramson and Evans obtained
  this law by a different method in their study of Lipschitz minorants
  of Lévy processes.
  
  Given a Brownian motion $W$ and four real numbers $\mu_1,\mu_2,a_1,a_2$
  such that $-a_1 \le 0 \le a_2$, $a_1+a_2>0$ and $-\mu_1 \le \mu_2$,
  we also compute the Laplace transforms of the successive times at which
  the process $(t,W_t)_{t \ge 0}$ hits the lines $x = -a_1-\mu_1t$
  and $x = a_2+\mu_2t$ alternately. 
  When $\mu_1,\mu_2,a_1,a_2$ are positive, this result provides an
  alternative proof of Doob's formula giving the probability of the event 
  $$[\forall t \ge 0 : -a_1 - \mu_1 t \le W_t \le a_2 + \mu_2 t].$$
\end{abstract}

\begin{flushleft}
\end{flushleft}
  
\section{Introduction}

Let $(B_t)_{t \in \rrf}$ be a two-sided Brownian motion, i.e. let
$(B_t)_{t \ge 0}$ and $(B_{-t})_{t \ge 0}$ be two independent standard 
Brownian motions. Almost surely, the times at which the function
$t \mapsto B_t(\omega)$ achieves its local maxima form a dense countable
subset $\mc \subset \rrf$. Describing in a meaningful way the distribution
of this subset is not simple.
A natural idea is to select only sufficiently important local maxima
to get a discrete subset. Several tools can be introduced to measure
the importance of a local maximum.

In~\cite{Neveu - Pitman}, Neveu and Pitman use heights:
given $h>0$, a time of $h$-maximum is a time $t$ at which $B$ achieves a
global maximum on the interval
$$\big[\sup\{s < t : B_s < B_t - h\}~,~\inf\{s > t : B_s < B_t - h\}\big].$$
Neveu and Pitman in fact study $h$-maxima and $h$-minima together. 

In~\cite{Leuridan}, Leuridan uses ranges: given $a>0$ and $b>0$, a time
$t$ of local maximum has a left range $\ge a$ and a right range $\ge b$
if $B$ achieves a global maximum at $t$ on the interval $[t-a,t+b]$.

In the present paper, we use slopes. Given $\mu>0$ and $\nu>0$, we consider
the drifted processes $(B^\mu_t)_{t \in \rrf}$ and $(B^{-\nu}_t)_{t \in \rrf}$
defined by $B^\mu_t := B_t+\mu t$ and $B^{-\nu}_t := B_t-\nu t$,
and we study the random set
\begin{eqnarray*}
  \mc^{\mu,\nu}
  &:=& \Big\{t \in \rrf : \big(\forall s < t,~\frac{B_s-B_t}{t-s} < \mu\big)
\text{ and } \big(\forall s > t,~\frac{B_s-B_t}{s-t} < \nu \big)\Big\} \\
  &=& \big\{t \in \rrf : \big(\forall s < t,~B^\mu_s < B^\mu_t\big)
      \text{ and } \big(\forall s > t,~B^{-\nu}_s < B^{-\nu}_t\big)\big\}.
\end{eqnarray*}

Before describing the distribution of the random set $\mc^{\mu,\nu}$, we first 
explain the relationship between the sets $\mc^{\mu,\nu}$ and $\mc$. First,
we note that 
$$\mc \subset \bigcup_{\mu>0,\nu>0} \mc^{\mu,\nu}.$$ 
Indeed, for every $t \in \mc$, the function $h \mapsto (B_{t+h}-B_t)/|h|$
is continuous on $\rrf^*$ and non-positive in some neighbourhood of $0$,
whereas the Law of Large Numbers yields 
$\lim_{|h| \to +\infty}(B_{t+h}-B_t)/|h| = 0$. 

The reverse inclusion is far less immediate. Consider the Dini derivatives,
defined at each time $t$ by
$$D^-B_t := \limsup_{h \to 0-}(B_{t+h}-B_t)/h,\quad 
D^+B_t := \limsup_{h \to 0+}(B_{t+h}-B_t)/h,$$
$$D_-B_t := \liminf_{h \to 0-}(B_{t+h}-B_t)/h,\quad 
D_+B_t := \liminf_{h \to 0+}(B_{t+h}-B_t)/h.$$
Note that 
$$\max(D^-B_t,D^+B_t) = \limsup_{h \to 0}(B_{t+h}-B_t)/h,$$
$$\min(D_-B_t,D_+B_t) = \liminf_{h \to 0}(B_{t+h}-B_t)/h.$$
Brownian motion is a L\'evy process with unbounded variation.
By Exercise 2.14 of \cite{Morters - Peres} applied to intervals with
rational endpoints, almost surely, the Dini derivatives at all local
maxima are infinite (one says that Brownian motion is {\it abrupt}).
Since $B$ has no (local) increase point or decrease point (Theorem 1
of~\cite{Dvoretzky - Erdos - kakutani} or Theorem 5.14
of~\cite{Morters - Peres}), Vigon's theorem (Theorem 2.5 of~\cite{Vigon})
applies and ensures that almost surely, for every $t \in \R$, one
of the following three situations occurs:
\begin{itemize}
\item either each of the four derivatives takes its generic value, i.e.
  $D^-B_t = D^+B_t = +\infty$ and $D_-B_t = D_+B_t = -\infty$, 
\item or $t$ is a local maximum or a local minimum
  (so $D^-B_t = D_-B_t = +\infty$ and $D^+B_t = D_+B_t = -\infty$
  or vice versa);
\item or one and only one of the four Dini derivatives does not take
  its generic value.
  \footnote{
    This situation does occur: the aim of
    Exercise 1.13 in~\cite{Morters - Peres} is to prove that almost surely,
    there exists a (random) time $t$ such that $D^+B_t= 0$. Given any real
    number $\lambda$, an application of the Cameron - Martin's formula shows
    that there exists almost surely a time $t$ such that $D^+B_t = \lambda$.
  }  
\end{itemize}
For all $\mu>0$ and $\nu>0$, set
\begin{eqnarray*}
  \mc^{\mu-,\nu-} \!\! 
  &:=& \!\!
       \Big\{t \in \rrf : \big(\forall s < t,~\frac{B_s-B_t}{t-s} \le \mu\big)
\text{ and } \big(\forall s > t,~\frac{B_s-B_t}{s-t} \le \nu \big)\Big\} \\
  &=& \!\! \big\{t \in \rrf : \big(\forall h < 0,~B^\mu_{t+h} \le B^\mu_t\big)
      \text{ and } \big(\forall h > 0,~B^{-\nu}_{t+h} \le  B^{-\nu}_t\big)\big\}.
\end{eqnarray*}
Then $\mc^{\mu,\nu} \subset \mc^{\mu-,\nu-}
\subset \{t \in \R : D_-B_t \ge -\mu \text{ and } D^+B_t \le \nu\}$,
so
$$\bigcup_{\mu>0,\nu>0} \mc^{\mu,\nu} 
  \subset \{t \in \R : D_-B_t > -\infty \text{ and } D^+B_t < +\infty\}.$$
Thus Vigon's theorem recalled above yields the almost sure inclusions
\begin{equation*}
  \bigcup_{\mu>0,\nu>0} \mc^{\mu,\nu} 
  \subset \{t \in \R : D_-B_t = +\infty \text{ and } D^+B_t = -\infty\}
  \subset \mc
\end{equation*}
As a result, almost surely,
\begin{equation}\label{Dini derivatives at local maxima}
  \bigcup_{\mu>0,\nu>0} \mc^{\mu,\nu} 
  = \{t \in \R : D_-B_t = +\infty \text{ and } D^+B_t = -\infty\}
  = \mc
\end{equation}
We will get another proof of the almost sure inclusion
$\mc^{\mu,\nu} \subset \mc$ while studying the distribution of the random set
$\mc^{\mu,\nu}$.

In fact, the inclusion $\mc^{\mu,\nu} \subset \mc^{\mu-,\nu-}$ is almost
surely an equality: when the inclusion is strict, one of the processes
$B^\mu$ or $B^{-\nu}$ must have two local maxima at the same height,
an event of probability zero.  

We now see other simple facts.
\begin{itemize}
\item The subsets $\mc^{\mu,\nu} \subset \mc^{\mu-,\nu-}$ are locally finite
  since $\mc^{\mu-,\nu-}$ is a closed subset of $\R$ having only isolated
  points, because at every local maximum of $B$,
  the left and right derivatives are $+\infty$ and $-\infty$, respectively. 

\item Almost surely, $\mc^{\mu,\nu}$ is non-empty. Indeed, by scaling,
$\ppf[\mc^{n\mu,n\nu} = \emptyset]$ does not depend
on $n \in \nnf$. Since $\mc$ is non-empty and is the increasing union
of the sets $\mc^{n\mu,n\nu}$, we have
$\ppf[\mc^{\mu,\nu} = \emptyset] = \ppf[\mc = \emptyset] = 0$. 

\item The random set $\mc^{\mu,\nu}$ is stationary. Indeed, for every
  $s \in \rrf$, the process $(B_{s+t}-B_s)_{t \in \rrf}$ has the same
  distribution as $B$, so $\mc^{\mu,\nu}-s$
  has the same distribution as $\mc^{\mu,\nu}$.
\end{itemize}
Hence, almost surely, $\mc^{\mu,\nu}$ is unbounded below and above
and can be written $\mc^{\mu,\nu} = \{S_n : n \in \zzf\}$,
where $(S_n)_{n \in \zzf}$ is an increasing sequence of real numbers,
numbered so that $S_{-1} \le 0 < S_0$. 
We prove that $\mc^{\mu,\nu}$ is a stationary renewal process,
like the random sets considered by Neveu and Pitman in~\cite{Neveu - Pitman},
and by Leuridan in~\cite{Leuridan}.

\begin{theo}\label{Distribution of the durations} Define $(S_n)_{n \in \zzf}$
  as above. Set $\Delta S_n := S_n-S_{n-1}$ for $n \in \zzf$ and
  $U := S_0/\Delta S_0$. 
  \begin{itemize}
  \item The random variables $U$ and $(\Delta S_n)_{n \in \zzf}$ are
    mutually independent.
  \item The random variable $U$ is uniformly distributed on $]0,1[$. 
  \item The durations $(\Delta S_n)_{n \in \zzf \setminus \{0\}}$ are i.i.d.
    and their common Laplace transform is given by 
  \begin{eqnarray*}
   \forall \beta > 0,~\eef[e^{-\beta \Delta S_1}]
   = 1 - \frac{(\sqrt{\mu^2+2\beta}-\mu)(\sqrt{\nu^2+2\beta}-\nu)}{2\beta}.
  \end{eqnarray*}
  In particular, $\eef[\Delta S_1] = 1/(2\mu\nu)$.
\item The law of $\Delta S_0$ is the size-biased distribution
  \footnote{This is the {\it inspection paradox}
    (see, for example \cite{Feller}).}
  obtained from the  law of $\Delta S_1$, i.e.
  $$\ppf[\Delta S_0 \in \d t] = 2\mu\nu t~\ppf[\Delta S_1 \in \d t].$$
\end{itemize}  
\end{theo}

Actually, the fact that $\mc^{\mu,\nu}$ is a stationary renewal process is a 
special case of theorem of Abramson and Evans. Abramson and
Evans~\cite{Abramson - Evans} fix $\alpha>0$ and a two-sided integrable
non-deterministic L\'evy process $X$ such that $|\eef[X_1]|<\alpha$.
They consider the $\alpha$-Lipschitz minorant $M$ of $X$, i.e. the
greatest $\alpha$-Lipschitz (random) function dominated by $X$, as well
as the `contact set' $\zc := \{t \in \rrf : M_t=\min(X_{t-},X_t)\}$.  
Theorem 2.6 of~\cite{Abramson - Evans} states that $\zc$ is a stationary
renewal process. When $\alpha = (\mu+\nu)/2$ and $X_t = -B_t-(\mu-\nu)t/2$
for all $t \in \R$, the contact set $\zc$ is precisely the set
$\mc^{\mu-,\nu-}$, which almost surely equals $\mc^{\mu,\nu}$. 
In this case, Proposition 8.1 of~\cite{Abramson - Evans} gives the
distribution of $S_0-S_{-1}$ (with our notation), which suffices
to recover the distribution of the entire point process $\mc^{\mu,\nu}$.
In~\cite{Evans - Ouaki}, Evans and Ouaki describe the excursion process
of the L\'evy process $X$ away from the contact set $\zc$. 

Although Theorem~\ref{Distribution of the durations} is a particular case of
Abramson and Evans results and is similar to the results given in 
\cite{Neveu - Pitman} and~\cite{Leuridan}, the proofs use different
methods. Our proof involves the subordinator 
$(\sigma^{\mu}_r)_{r \ge 0}$ defined by
$\sigma^{\mu}_r:= \inf\{t \ge 0 : W^{\mu}_t > r\} \text{ for } r \ge 0$,
where $W$ is a standard Brownian motion.
Call $\Pi_\mu$ the L\'evy measure of $(\sigma^{\mu}_r)_{r \ge 0}$ and
$G_\mu : \rrf \to \rrf$ the function defined by
$$G_\mu(x) = \1_{x>0}\Pi_\mu(]x,+\infty[)
= \1_{x>0} \int_x^\infty \frac{e^{-\mu^2y/2}}{\sqrt{2\pi y^3}} \d y.$$
Then we can give an expression for the tail distribution function of
$\Delta S_1$. 

\begin{prop}\label{Tail distribution of T2-T1} 
  For every $s>0$,
  $$\ppf[\Delta S_1 > s] = \frac{1}{2}(G_\mu*G_\nu)(s).$$
  Moreover, the tail distribution function of $\Delta S_1$ is continuous
  on $\rrf$ and (strictly) decreasing on $\rrf_+^*$.  
\end{prop}



Once we know that $(S_n)_{n \in \zzf}$ is a stationary renewal process,
the distribution of the time $S_0$ is sufficient to recover
the distribution of $\Delta S_0$ and therefore the distribution of
the entire process. One could try to compute directly the distribution
of $S_0$ from the following observations. 
\begin{itemize}
\item For all $\ell > 0$, the random variables
  $S^\mu_0 := \sup\{B^\mu_s-B^\mu_0 : s \le 0\}$, 
  $S^{-\nu}_\ell := \sup\{B^{-\nu}_s - B^{-\nu}_\ell : s \ge \ell\}$
  and the $\sigma$-field
  $\fc_{0,\ell}$ generated by the increments of $B$ on the time interval
  $[0,\ell]$  are independent.
\item The random variables $S^\mu_0$, $S^{-\nu}_\ell$ are exponential,
  with respective parameters $2\mu$ and $2\nu$.
\item For all $\ell > 0$, the events $[S_0 \le \ell]$,
  $\big[ \mc^{\mu,\nu} \cap [0,\ell] \ne \emptyset \big]$
  and $\big[\exists t \in [0,\ell] : B^\mu_t - B^\mu_0 > S^\mu_0
  \text{ and } B^{-\nu}_t - B^{-\nu}_\ell  > S^{-\nu}_\ell \big]$
  coincide up to null events. 
\end{itemize}
However, this approach leads to a sum of integrals, including a quadruple
integral for which we do not know an expression in standard functions.

Similar techniques allow us to compute the Laplace transform of successive
hitting times of two lines by a standard Brownian motion $W = (W_t)_{t \ge 0}$.
Fix four real numbers $\mu_1,\mu_2,a_1,a_2$ such that
$-a_1 \le 0 \le a_2$, $a_1+a_2>0$ and $-\mu_1 \le \mu_2$, so that
$(a_2 + \mu_2t)-(-a_1 - \mu_1 t) \ge a_1+a_2>0$ for all $t \ge 0$. 
For $i \in \{1,2\}$, consider the stopping times
$\sigma_{i,0} \le \sigma_{i,1} \le \sigma_{i,2} \le \ldots$ defined by
$$\sigma_{1,0} := \inf\{t \ge 0 : W_t < -a_1 - \mu_1 t\},$$
$$\sigma_{2,0} := \inf\{t \ge 0 : W_t > ~a_2 + \mu_2 t\},$$
and for all $n \ge 1$,
$$\sigma_{i,n} := \inf\{t \ge \sigma_{i,n-1} : W_t > ~a_2 + \mu_2 t\}
\text{ if $i+n$ is even,}$$
$$\sigma_{i,n} := \inf\{t \ge \sigma_{i,n-1} : W_t < -a_1 - \mu_1 t\}
\text{ if $i+n$ is odd.}$$
Setting $j = 3-i$, we have for every $n \ge 1$, 
$\sigma_{i,n} = \sigma_{j,n-1}$ on the event $[\sigma_{i,0} < \sigma_{j,0}]$.
We compute the Laplace transform of $\sigma_{i,n}$, and set
$\Lambda_{i,n}(\lambda) := -\ln \eef[\exp(-\lambda \sigma_{i,n})]$
for $\lambda>0$, with the convention $\exp(-\lambda \sigma_{i,n})=0$
on the event $[\sigma_{i,n}=+\infty]$.

\begin{theo}
  \label{Laplace transform of successive hitting times}
  Keep the notation above. For every integer $n \ge 0$ and every
  $\lambda>0$, set
  $g_i(\lambda) := \mu_i + \sqrt{\mu_i^2+2\lambda}$,
  $\mu_{i,n} := \mu_i$ if $n$ is even,
  $\mu_{i,n} := \mu_j$ if $n$ is odd, 
  $g_{i,n}(\lambda) := \mu_{i,n} + \sqrt{\mu_{i,n}^2+2\lambda}$,
  $p_{i,n} := \ppf[\sigma_{i,n}<+\infty]$.
  For every integer $k \ge -1$, set $A_{i,k} := a_i + k(a_i+a_j)$.  
  Then for every $k \ge 0$,
  \begin{eqnarray*}
    \Lambda_{i,2k}(\lambda)\!\!\!\!
    &=& \!\!\!\! 2\mu_ikA_{i,k-1} + 2\mu_jkA_{i,k} + g_i(\lambda)A_{i,2k} \\
    \Lambda_{i,2k+1}(\lambda)\!\!\!\!
    &=& \!\!\!\! 2\mu_i(k+1)A_{i,k} + 2\mu_jkA_{i,k} + g_j(\lambda)A_{i,2k+1}.
  \end{eqnarray*}
  In particular, with the notation $\mu_+ := \max(0,\mu)$,
  \begin{eqnarray*}
    p_{i,2k} &=& \exp(-2\mu_ikA_{i,k-1}-2\mu_jkA_{i,k}-2(\mu_i)_+A_{i,2k}),\\
    p_{i,2k+1} &=& \exp(-2\mu_i(k+1)A_{i,k}-2\mu_jkA_{i,k}-2(\mu_j)_+A_{i,2k+1}).
  \end{eqnarray*}
  Thus, for every integer $n \ge 0$,
  $$\eef[\exp(-\lambda \sigma_{i,n})]
  = p_{i,n}e^{-A_{i,n}\big(\sqrt{\mu_{i,n}^2+2\lambda}-|\mu_{i,n}|\big)}.$$
  The distribution of $\sigma_{i,n}$ is $p_{i,n}$ times the distribution
  of the hitting time of $A_{i,n}$ by the Brownian motion with drift
  $|\mu_{i,n}|$ plus $1-p_{i,n}$ times the Dirac mass at $+\infty$.
  If $A_{i,n} > 0$, this gives 
  $$\ppf[\sigma_{i,n} \in \d t]
  = p_{i,n}\frac{A_{i,n}\1_{t>0}}{\sqrt{2\pi t^3}}
  e^{-(A_{i,n}-|\mu_{i,n}|t)^2/(2t)}\d t
  + (1-p_{i,n})\delta_{+\infty}(\d t).$$
  If $A_{i,n} = 0$ (i.e. if $n=0$ and $a_i=0$),
  then $\sigma_{i,n} = 0$ almost surely. 
\end{theo}

Theorem~\ref{Laplace transform of successive hitting times} enables us to
recover the distribution of $\sigma := \min(\sigma_{1,0},\sigma_{2,0})$,
already obtained by Barba Escriba~\cite{Barba Escriba} and 
Hall~\cite{Hall}, and therefore Doob's formula giving the probability
that a Brownian motion remains
between two given affine functions: formula (4.3) in~\cite{Doob}.

\begin{coro}\label{Doob's formula}
  Keep the notation of
  Theorem~\ref{Laplace transform of successive hitting times}.
  Then for all $\lambda > 0$, 
  $$\eef[\exp(-\lambda\sigma)]
  = \sum_{n=0}^{+\infty} (-1)^n \sum_{i=1}^2
  p_{i,n} e^{-A_{i,n}\big(\sqrt{\mu_{i,n}^2+2\lambda}-|\mu_{i,n}|\big)}.$$
  Assume furthermore that $\mu_1>0$ or $\mu_2>0$ and 
  consider the event
  $$E = [\forall t \ge 0 : -a_1 - \mu_1 t \le W_t \le a_2 + \mu_2 t]
  = [\sigma = +\infty].$$
  Then
  $$\ppf(E) = 1 - \sum_{n=0}^{+\infty} (-1)^n (p_{1,n} + p_{2,n}).$$
\end{coro}

Drouilhet and Ycart give other expressions in~\cite{Drouilhet - Ycart} 
of $\ppf(E)$ enabling efficient numerical computations.
Given a standard Brownian bridge $(X_s)_{0 \le s \le 1}$, the process
$(W_t)_{t \ge 0}$ defined by $W_t := (1+t)X_{t/(1+t)}$ is a standard Brownian
motion. Thus the event $E$ has the same probability as the event 
$$[\forall s \in [0,1] : -a_1(1-s) - \mu_1s \le X_s \le a_2(1-s) + \mu_2s].$$

When $\mu_1=a_1$ and $\mu_2 = a_2$, the formulas get simpler and provide the
joint distribution of the minimum and the maximum of a standard
Brownian bridge. 

\begin{coro} For every $a_1>0$ and $a_2>0$, 
  \begin{eqnarray*}
    \ppf[\forall s \in [0,1] : -a_1 \le X_s \le a_2]
    &=& \ppf[\forall t \ge 0 : -a_1(1+t) \le W_t \le a_2(1+t)] \\
    &=& 1 - \sum_{n=0}^{+\infty} (-1)^n (p_{1,n} + p_{2,n}),
   \end{eqnarray*}     
  where for $(i,j) := (1,2) \text{ or } (2,1)$ and for every $k \ge 0$,
\begin{eqnarray*}
    p_{i,2k}
    &=& e^{-2[(k+1)^2a_i^2+2k(k+1)a_ia_j +k^2a_j^2]} 
      = e^{-2[(k+1)a_i + ka_j]^2}, \\
    p_{i,2k+1}
    &=& e^{-2[(k+1)^2a_i^2+2(k+1)^2a_ia_j +(k+1)^2a_j^2]}
      = e^{-2(k+1)^2(a_i+a_j)^2}.
\end{eqnarray*}     
\end{coro}

When $a_1 = a_2 = a$, we get $p_{i,n} = e^{-2(n+1)^2a^2}$
for every $i \in \{1,2\}$ and $n \ge 0$, so  
we recover the well-known Kolmogorov -- Smirnov distribution. 
  $$\ppf\big[ \forall s \in [0,1],~|X_s| \le a \big]
  = 1 + 2\sum_{k \ge 1} (-1)^k e^{-2k^2a^2}.$$

\section{Preliminary results}\label{Preliminary results}

\subsection{Hitting times for a Brownian motion with drift}
\label{Hitting times}

Let $W = (W_t)_{t \ge 0}$ be a standard Brownian motion and
$\mu$ be any real number. Consider the drifted Brownian motion
$W^{\mu}$ defined by $W^{\mu}_t := W_t + \mu t$ and the random times
$\sigma^{\mu}_a := \inf\{t \ge 0 : W^{\mu}_t > a\} \text{ for } a \ge 0$.
Then the process $(\sigma^{\mu}_{a})_{a \ge 0}$ is a subordinator.
The Laplace transform of $\sigma^{\mu}_a$ --
with the convention $\exp(-\infty) = 0$ -- is given by
\begin{equation}
  \label{Laplace transform of hitting time by a drifted Brownian motion}
  \forall \lambda>0,~
  \eef[e^{-\lambda \sigma^{\mu}_a}] = e^{-g(\lambda)a} \text{ where }
  g(\lambda) := -\mu+\sqrt{\mu^2+2\lambda}.
\end{equation}
The function $g$ is the Laplace exponent of the subordinator
$(\sigma^{\mu}_{a})_{a \ge 0}$ and the quantity $g(0+) = |\mu|-\mu = 2\mu_-$
is its killing rate. Since
\begin{equation}\label{Levy measure}
\sqrt{\mu^2+2\lambda}-|\mu| 
= \int_0^\infty \frac{e^{-\mu^2x/2}}{\sqrt{2\pi x^3}} (1-e^{-\lambda x}) \d x,
\end{equation}
we derive that the L\'evy measure of the subordinator
$(\sigma^{\mu}_{a})_{a \ge 0}$ is the measure $\Pi_\mu$ given by 
$$\Pi_\mu(\d x) := \1_{x>0} \frac{e^{-\mu^2x/2}}{\sqrt{2\pi x^3}} \d x.$$
Letting $\lambda$ go to $0$ in
Equation~(\ref{Laplace transform of hitting time by a drifted Brownian motion})
yields 
\begin{equation}\label{maximum of a drifted Brownian motion}
  \ppf\Big[ \sup_{t \ge 0} W^{\mu}_t > a \Big]
  = \ppf[\sigma^{\mu}_{a} < +\infty] = e^{(\mu-|\mu|)a} = \min(e^{2\mu a},1).
\end{equation}
Moreover, looking at the derivative with respect to $\lambda$ at $0+$ yields 
\begin{equation*}
  \eef[\sigma^\mu_a] = a/\mu \text{ if } \mu>0, \quad
  \eef[\sigma^\mu_a] = +\infty \text{ if } \mu \le 0.
\end{equation*}
For $a>0$, the distribution of $\sigma^{\mu}_{a}$ is given by
\begin{equation}\label{density of hitting time}
\ppf[\sigma^{\mu}_{a} \in \d t]
= \1_{[t>0]}\frac{a}{\sqrt{2\pi t^3}} e^{-(a-\mu t)^2/(2t)}~\d t +
(1-e^{2\mu a})_+~\delta_{+\infty}(\d t),
\end{equation}
where $x_+ := \max(0,x)$ and $x_- := \max(0,-x)$ for every real number $x$. 


In the sequel, we will also use the identity below.

\begin{lemm}\label{integral}
  For every $\theta \in \rrf_+$, 
  $$\int_0^\infty \frac{e^{-\theta^2 s/2} \times e^{-s^{-1}/2}}{\sqrt{2\pi s^3}}
  \d s = e^{-\theta}.$$
\end{lemm}

\begin{demo}
  Call $I(\theta)$ the integral on the left-hand side.
  Using the dominated convergence theorem and the change
  of variable $t = 1/(\theta^2s)$, one checks that the function $I$
  thus defined is continuous on $\rrf_+$ and that $I' = -I$ on
  $\rrf_+^*$. Since $I(0)=1$, the conclusion follows.
  \hfill $\square$
\end{demo}

\subsection{Excursions of a drifted Brownian motion below its current maximum}

Let $(W_t)_{t \ge 0}$ be a standard Brownian motion and $\mu \in \rrf_+$.
For all $t \ge 0$, set $W^\mu_t := W_t+\mu t$ and
$\overline{W^\mu_t} := \sup\{W_s+\mu s : s \in [0,t]\}$. The excursion
intervals of the process $W^\mu$ below its current maximum are the
connected components of the random open set
$\{t \in \R_+^* : W^\mu_t < \overline{W^\mu_t}\}$.
In our alternative proof of the almost sure inclusion
$\mc^{\mu,\nu} \subset \mc$, we will use the next lemma.  

\begin{lemm}\label{right derivative}
  Almost surely, for every time $t$ which begins an excursion of $W^\mu$
  below its current maximum, $(W^\mu_{t+h}-W^\mu_t)/h \to -\infty$
  as $h \to 0+$.
\end{lemm}

\begin{demo}
For each $T \in \rrf_+$, the distribution of $(W^\mu_t)_{0 \le t \le T}$
is equivalent to the distribution of $(W_t)_{0 \le t \le T}$.
Hence, one only needs to consider the case where $\mu=0$.
Since all beginning times of excursions of $W$ below its current maximum are
local maxima of $W$, equation~(\ref{Dini derivatives at local maxima})
proves Lemma~\ref{right derivative} when $\mu=0$. 

Here is an alternative argument.
Each excursion of $W$ below its current maximum $\overline{W}$
straddles some rational time. For each rational time $r$,
the excursion straddling $r$ is the process
$(W_{g_{r}} - W_{g_{r}+t})_{0 \le t \le d_{r}-g_{r}}$, where $g_{r}$ and
$d_{r}$ are the last zero before $r$ and the first zero after $r$ of
$\overline{W}-W$.
Conditionally on $d_{r}-g_{r} = \ell$, this
excursion is a 3-dimensional Bessel bridge from $0$ to $0$ with length $\ell$.

Given a 3-dimensional standard Brownian motion $Z$ and $\ell>0$,
the process $Z'$ defined by $Z'_0=0$ and $Z'_t = tZ_{1/t}$ for $t>0$ is also 
a 3-dimensional standard Brownian motion. Thus, the process
$(Z'_t-(t/\ell)Z'_\ell)_{0 \le t \le \ell}$ is a 3-dimensional Brownian bridge
from $0$ to $0$, with length $\ell$ and the process
$\rho^\ell := (|Z'_t-(t/\ell)Z'_\ell|)_{0 \le t \le \ell}$
is a 3-dimensional Bessel bridge from $0$ to $0$, with length $\ell$,
where $|\cdot|$ denotes the Euclidean norm on $\rrf^3$.
Since $|Z_t| \to +\infty$ almost surely when $t \to +\infty$, we derive
$$\rho^\ell_t/t = |Z'_t-(t/\ell)Z'_\ell|/t = |Z_{1/t}-Z_{1/\ell}| \to +\infty
\text{ almost surely as } t \to 0+.$$
The proof is complete. \hfill $\square$
\end{demo}

%


\subsection{Using drifted subordinators}

Keep the notation of subsection~\ref{Hitting times}. Fix $\mu>0$ and $\nu>0$.
The strong law of large numbers yields $\sigma^{\mu}_r/r \to 1/\mu$
almost surely as $r \to +\infty$. 
Since $\mu^{-1} > (\mu+\nu)^{-1}$, the random time
$R :=\inf\{r \ge 0 : \sigma^\mu_r > (\mu+\nu)^{-1}r\}$
is almost surely finite.  
In this subsection, we compute the Laplace transform of the random variable
$\sigma^{\mu}_R$.

\begin{prop}\label{Laplace transform of sigma R}
  For every $\beta > 0$, 
 \begin{eqnarray*}
  \eef[e^{-\beta \sigma^\mu_R}] 
  = 1 - \frac{\sqrt{\mu^2+2\beta}-\mu}
      {\nu+\sqrt{\nu^2+2\beta}} 
  = 1 - \frac{(\sqrt{\mu^2+2\beta}-\mu)(\sqrt{\nu^2+2\beta}-\nu)}{2\beta}.
\end{eqnarray*} 
\end{prop}

We prove Proposition~\ref{Laplace transform of sigma R} in two ways.
Our first method relies on a formula stated by Bertoin, valid
for all integrable drifted subordinators.

\begin{prop}\label{Lemma 2.6 and Proposition 2.7 of Bertoin}
  {\bf (Lemma 2.6 and Proposition 2.7 of~\cite{Bertoin})} 
  Let $\sigma$ be a non-trivial integrable subordinator with zero drift
  and no killing, and $\Pi$ be its L\'evy measure.
  Fix $c>0$. Let $Y$ be the L\'evy process defined by $Y_r := \sigma_r-cr$ 
  and $R :=\inf\{r \ge 0 : Y_r > 0\}$. 
  Then $Y_r \sim -cr$ as $r \to 0+$, so $R>0$ almost surely
  (but $R$ can be infinite) and for every $r>0$, 
  \begin{equation}\label{conditional probability}
  \ppf\big[R \ge r~\big|~\sigma(Y_r)\big] = \max\Big(\frac{-Y_r}{cr} , 0 \Big).
\end{equation}
Moreover, the distribution of the triple $(R,Y_{R-},\Delta Y_R)$ under
$\ppf[\cdot|R<+\infty]$ is given by 
  $$\ppf[R \in \d r~;~Y_{R-} \in \d y~;~\Delta Y_R \in \d z]
  = \1_{[r>0]}\1_{[z>-y>0]} \frac{-y}{cr} \d r \ppf[Y_r \in \d y] \Pi(\d z).$$
\end{prop}

The proof is rather simple and I reproduce it below, since the long-term
access to these lecture notes is uncertain, and since I have not found
the formula elsewhere.

\begin{demo}
  Recall that the jump process
  $(\Delta Y_r)_{r \ge 0} = (\Delta \sigma_r)_{r \ge 0}$ is a Poisson point
  process with intensity measure $\Pi$, and that for every $\lambda \ge 0$
  and $r \ge 0$, 
  $$\eef[e^{-\lambda \sigma_r}]
  = \exp\Big(-r\int_0^{+\infty}(1-e^{-\lambda x}) \d\Pi(x)\Big).$$
  By assumption, the quantity
  $\displaystyle \eef[\sigma_1] = \int_0^{\infty}x \d\Pi(x)$
  is finite.
  
  Using the independence and the stationarity of the increments of $Y$,
  and the right-continuity of $Y$, one checks that the process $(M_r)_{r>0}$
  defined by $M_r = \sigma_r/r$ is a backwards positive martingale.
  In particular, $M_r$ converges almost surely as $r \to 0+$.
  Furthermore, for every $r>0$,
  $$\eef[e^{-M_r}] = \eef[e^{-(1/r)\sigma_r}]
  = \exp\Big(\int_0^\infty -r(1-e^{-x/r}) \d\Pi(x) \Big).$$
  Thanks to the inequalities $0 \le e^{-M_r} \le 1$ and
  $0 \le r(1-e^{-x/r}) \le x$, the dominated convergence theorem
  applies to both sides, so $\eef[e^{-M_{0+}}] = 1$. Since
  $e^{-M_{0+}} \le 1$, we get $e^{-M_{0+}} = 1$ almost surely.
  Thus $\sigma_r/r \to 0$ almost surely as $r \to 0$,
  so $Y_r \sim -cr$ as $r \to 0$. Hence $R>0$ almost surely.  

  Moreover, since $M_r$ has only negative jumps as $r$ decreases,
  the optional stopping theorem yields for all $r>0$, 
\begin{eqnarray*}
  \ppf\big[R \ge r~\big|~\sigma(Y_r)\big]
  &=& \ppf\big[\forall s \in~]0,r[,~Y_s/s \le 0~\big|~\sigma(Y_r)\big] \\
  &=& \ppf\big[\forall s \in~]0,r[,~M_s \le c~\big|~\sigma(M_r)\big] \\
  &=& \max(1-M_r/c , 0),  
\end{eqnarray*}
which proves equality~(\ref{conditional probability}).

Let $F : \R_+^* \times \R_- \times \R_+^* \to \R_+$ be any Borel function,
and set 
$$G(r,y) := \int_{]0,+\infty[} \1_{[z>-y]} F(r,y,z) \d\Pi(z).$$
On the event $[R < +\infty]$, right-continuity gives $Y_R \ge 0$ and the
strong Markov property gives $Y_{R+h}-Y_R \sim -ch$ as $h \to 0+$, hence 
$Y_R > 0$. With the convention that $F(R,Y_{R-},\Delta Y_R)=0$
on $[R=+\infty]$, we have
$$F(R,Y_{R-},\Delta Y_R)
= \sum_{r>0} \1_{[r \le R]}\1_{[\Delta Y_r > -Y_{r-}]}F(r,Y_{r-},\Delta Y_r).$$
The processes $(\1_{[r \le R]})_{r > 0}$ and $(Y_{r-})_{r > 0}$ are predictable,
so the compensation formula applies.
Using also equality~(\ref{conditional probability}), we get 
\begin{eqnarray*}
  \eef[F(R,Y_{R-},\Delta Y_R)]
  &=& \eef\Big[ \int_{\R_+^*} \1_{[r \le R]} G(r,Y_{r-}) \d r \Big] \\
  &=& \int_{\R_+^*} \eef\big[\1_{[r \le R]} G(r,Y_{r})\big] \d r \\ 
  &=& \int_{\R_+^*}
      \eef\Big[ \frac{\max(-Y_r,0)}{cr} G(r,Y_r) \Big] \d r \\
  &=& \int_{\R_+^*} \Big( \int_{\R_-}
      \frac{-y}{cr} G(r,y) \ppf[Y_r \in \d y] \Big) \d r.
\end{eqnarray*}
The conclusion follows. \hfill $\square$ 
\end{demo}

We apply this identity to the subordinator 
$(\sigma^\mu_r)_{r \ge 0}$ and to $c:=(\mu+\nu)^{-1}$.
The L\'evy measure $\Pi_\mu$ is the measure with density 
$$x \mapsto \1_{x>0} e^{-\mu^2x/2}/(\sqrt{2\pi x^3}).$$
By equation~(\ref{density of hitting time}), the density of $Y_r$ is given by
$$f_{Y_r}(y) = f_{\sigma^\mu_r}(y+cr)
= \1_{[y+cr>0]}\frac{r}{\sqrt{2\pi(y+cr)^3}} e^{-(r-\mu(y+cr))^2/(2(y+cr))}.$$
Hence, the triple $(R,Y_{R-},\Delta Y_R)$ admits a density given by
$$f_{(R,Y_{R-},\Delta Y_R)}(r,y,z)
= \1_{[0<-y<cr]}\1_{[z>-y>0]} |y|
\frac{e^{-(r-\mu(y+cr))^2/(2(y+cr))}}{c\sqrt{2\pi(y+cr)^3}}
\frac{e^{-\mu^2z/2}}{\sqrt{2\pi z^3}}.$$
When $\mu \ne \nu$, it seems impossible to express the density of
$\sigma^\mu_R = cR + Y_{R-} + \Delta Y_R$ with the usual functions.
Proposition 8.3 of~\cite{Abramson - Evans} gives the density for
equal slopes.  For general slopes, we compute its Laplace transform.

Since $\sigma^\mu_{R-} = Y_{R-} + cR$ and since the distribution of
$\sigma^\mu_{R-}$ is carried by $~]0,+\infty[$, the density of
$(\sigma^\mu_{R-},Y_{R-},\Delta Y_R)$ is given by
\begin{eqnarray*}
f_{(\sigma^\mu_{R-},Y_{R-},\Delta Y_R)}(x,y,z) \!\!
  &=& \!\! \1_{[x>0]}\1_{[z>-y>0]} |y|
      \frac{e^{-(c^{-1}(x-y)-\mu x)^2/(2x)}}{c^2\sqrt{2\pi x^3}}
      \frac{e^{-\mu^2z/2}}{\sqrt{2\pi z^3}}.
\end{eqnarray*}
The equality $c^{-1}=\mu+\nu$ yields
$$e^{-(c^{-1}(x-y)-\mu x)^2/(2x)}
  = e^{-(\nu x - (\mu+\nu) y)^2/(2x)}
  = e^{-\nu^2 x/2} e^{-(\mu+\nu)^2y^2/(2x)} e^{\nu(\mu+\nu)y}.$$
Fix $\beta \ge 0$. The change of variable $x = (\mu+\nu)^2y^2s$
and Lemma~\ref{integral} applied to
$\theta = -\sqrt{\nu^2+2\beta}(\mu+\nu)y > 0$ yield
\begin{eqnarray*}
  \int_0^\infty e^{-\beta x}
  \frac{e^{-\nu^2 x/2} e^{-(\mu+\nu)^2y^2/(2x)}}{c^2\sqrt{2\pi x^3}} \d x \!\!
  &=& \!\! \int_0^\infty 
      \frac{e^{-(\nu^2+2\beta)(\mu+\nu)^2y^2 s/2} e^{-s^{-1}/2}}
      {c^2(\mu+\nu)|y|\sqrt{2\pi s^3}} \d s \\
  &=& \!\! \frac{\mu+\nu}{|y|} e^{(\mu+\nu)\sqrt{\nu^2+2\beta}y}.  
\end{eqnarray*}
Hence 
\begin{eqnarray*}
  \eef[e^{-\beta \sigma^\mu_R}] \!\!
  &=& \!\! \eef[e^{-\beta \sigma^\mu_{R-}}e^{-\beta \Delta Y_R}] \\
  &=& \!\!\int_{\rrf^3} e^{-\beta x}e^{-\beta z}
      f_{(\sigma^\mu_{R-},Y_{R-},\Delta Y_R)}(x,y,z) \d x \d y \d z \\ 
  &=& \!\! \int_0^\infty \Big(
      \int_{-z}^0 (\mu+\nu) e^{(\mu+\nu)(\nu+\sqrt{\nu^2+2\beta})y} \d y \Big)
      e^{-\beta z} \frac{e^{-\mu^2z/2}}{\sqrt{2\pi z^3}} \d z \\ 
  &=& \!\! \int_0^\infty \frac{1-e^{-(\mu+\nu)(\nu+\sqrt{\nu^2+2\beta})z}}
      {\nu+\sqrt{\nu^2+2\beta}} \frac{e^{-(\mu^2+2\beta)z/2}}{\sqrt{2\pi z^3}}
      \d z.
\end{eqnarray*}
Equality~\ref{Levy measure} yields
\begin{eqnarray*}
  \eef[e^{-\beta \sigma^\mu_R}] \!\!
  &=& \!\!\frac{\sqrt{\mu^2+2\beta + 2(\mu+\nu)(\nu+\sqrt{\nu^2+2\beta})}-
      \sqrt{\mu^2+2\beta}}
      {\nu+\sqrt{\nu^2+2\beta}},
\end{eqnarray*}
which proves Proposition~\ref{Laplace transform of sigma R}
thanks to the identity
\begin{eqnarray*}
  \mu^2+2\beta + 2(\mu+\nu)(\nu+\sqrt{\nu^2+2\beta}) \!\! 
  &=& \!\! \big(\mu+\nu + \sqrt{\nu^2+2\beta}\big)^2. 
\end{eqnarray*}

\paragraph{Alternative method.} We can also use the formula given by Chiu and
Yin in Lemma 1.3 of~\cite{Chiu - Yin}. See also Equation (3.10) 
of~\cite{Kuznetsov - Kyprianou - Rivero}. 
Chiu and Yin indicate that this formula comes from \'Emery \cite{Emery}, 
although it is not easy to spot the formula in \'Emery's paper. 
This formula applies to any L\'evy process $X$ having only negative jumps 
(and having possibly a Gaussian component). In~\cite{Chiu - Yin}, 
the Laplace exponent $\psi$ of $X$ is defined by 
$\eef[e^{\lambda X_r}] = e^{\psi(\lambda)r}$ for all $\lambda \ge 0$ and 
$r \ge 0$ (without any minus sign). 

Assume that the random variable $X_1$ is not deterministic and that 
$\ppf[X_1>0]>0$. Then $\psi$ is a strictly convex function, which tends
to $+\infty$ at $+\infty$. Thus, $\psi$ vanishes at most at two points,
$0$ and $z_0 \ge 0$ and induces an increasing bijection  from
$[z_0,+\infty[$ to $[0,+\infty[$. Its inverse is denoted by $\psi^{-1}$.

For every $\beta \ge 0$, the function $\psi_\beta$ defined on
$[-\beta,+\infty[$ by
$$\psi_\beta(\lambda) := \psi(\beta+\lambda) - \psi(\beta)$$
is still the Laplace exponent of a L\'evy process having only negative jumps:
replacing $\psi$ by $\psi_\beta$ is equivalent to multiply the L\'evy measure
(carried by $]-\infty,0[$) by the density $x \mapsto e^{\beta x}$. 
The function $\psi_\beta$ induces a bijection from
$[z_0-\beta,+\infty[$ to $[-\psi(\beta),+\infty[$
whose inverse bijection is given by
$$\psi_\beta^{-1}(\theta) = \psi^{-1}\big(\theta+\psi(\beta)\big) - \beta.$$

For every $p \ge 0$, the function
$\lambda \mapsto 1/(\psi_\beta(\lambda)-p)$
restricted to the interval $]\psi_\beta^{-1}(p),+\infty[$ is the Laplace
transform of some continuous non-negative function $W_\beta^{(p)}$ on
$[0,+\infty[$ (see~\cite{Bertoin 1997}).
Extend $W_\beta^{(p)}$ to $\rrf$ by setting $W_\beta^{(p)}(\theta) = 0$
when $\theta < 0$, and define the function $Z_\beta^{(p)}$ on $\rrf$ by
$$Z_\beta^{(p)} = 1 + p \int_{-\infty}^\cdot  W_\beta^{(p)}(\theta)\d\theta.$$

For every $y \in \R$, let $R_{y} := \inf\{r>0 : X_r<y\}$.  
The joint Laplace transform of $(R_{y},-X_{R_{y}})$ for $y \le 0$ is known. 

\begin{lemm} {\bf (Lemma 1.3. of~\cite{Chiu - Yin} and Equation (3.10)
    of~\cite{Kuznetsov - Kyprianou - Rivero}).}
Let $y \le 0$. For every $\beta \ge 0$ and $\alpha > \max(0,\psi(\beta))$,  
$$\eef[\exp(-\alpha R_{y} + \beta X_{R_{y}})]
= Z_\beta^{(p)}(-y) - W_\beta^{(p)}(-y)  p / \psi_\beta^{-1}(p),
\text{ with } p:= \alpha - \psi(\beta).$$
\end{lemm}

Since $Z_\beta^{(p)}(0)=1$, we have 
$$\eef[\exp(-\alpha R_{0} + \beta X_{R_{0}})]
= 1 - W_\beta^{(p)}(0)
\times \frac{\alpha-\psi(\beta)}{\psi^{-1}(\alpha) - \beta}.$$
By continuity of $W_\beta^{(p)}$ at $0+$ and by Hardy or Karamata's Tauberian
theorem (see~\cite{Feller}, Chapter XIII),
\begin{equation}\label{using a Tauberian theorem}
W_\beta^{(p)}(0)
= \lim_{a \to 0+}\frac{1}{a} \int_0^a W_\beta^{(p)}(x) \d x
= \lim_{\theta \to +\infty} \frac{\theta}{\psi_\beta(\theta)-p}.
\end{equation}
In our situation, we apply the formula to the L\'evy process $X$ 
defined by $X_r := cr - \sigma^\mu_r$, where $c=1/(\mu+\nu)$.
For all $\lambda \ge 0$,
$$\eef[e^{\lambda X_r}] = e^{\lambda cr} e^{-r(\sqrt{\mu^2+2\lambda}-\mu)}
\text{ so } \psi(\lambda) = c\lambda - \sqrt{\mu^2+2\lambda} + \mu.$$
Equation~(\ref{using a Tauberian theorem}) yields
$W_\beta^{(p)}(0) = 1/c = \mu+\nu$.
Moreover, $z_0 = 2c^{-1}(c^{-1}-\mu) = 2\nu(\mu+\nu)$ and for all
$\theta \ge 0$, 
\begin{eqnarray*}
  \psi^{-1}(\theta)
  &=& c^{-2}\big(1-c\mu+c\theta + \sqrt{(1-c\mu)^2+2c\theta}\big) \\
  &=& c^{-1}\big(c^{-1}-\mu+\theta + \sqrt{(c^{-1}-\mu)^2+2c^{-1}\theta}\big) \\
  &=& (\mu+\nu) \big(\nu+\theta + \sqrt{\nu^2+2(\mu+\nu)\theta}\big)
\end{eqnarray*}
Putting things together, we get 
\begin{eqnarray*}
  \eef[\exp(- \beta \sigma^\mu_R)]
  &=& \eef[\exp(-c\beta R_{0} + \beta X_{R_{0}})] \\
  &=& 1 - (\mu+\nu) \times
      \frac{c\beta-\psi(\beta)}{\psi^{-1}(c\beta) - \beta} \\
  &=& 1 - \frac{\sqrt{\mu^2+2\beta}-\mu}
      {\nu + \sqrt{\nu^2+2\beta}}, 
\end{eqnarray*}
which proves Proposition~\ref{Laplace transform of sigma R}.

\section{Proof of Theorem~\ref{Distribution of the durations}
  and Proposition~\ref{Tail distribution of T2-T1}}

\subsection{Proof of Theorem~\ref{Distribution of the durations}}

We split the proof into different parts: ergodicity, finiteness
of the intensity, description of $\mc^{\mu,\nu} \cap~]0,+\infty[$
involving hitting times, introduction of backward stopping times,
computation of the distribution.

\paragraph{Ergodicity.}

Call $\wwf$ the two-sided Wiener space, i.e. the set of all continuous
functions $b : \rrf \to \rrf$ such that $b(0) = 0$. For every $s \in \rrf$,
the operator $\theta_s : \wwf \to \wwf$ defined by
$\theta_s(b)(t) := b(s+t)-b(s)$ preserves the distribution of $B$
(viewed as a random function). Furthermore, by the independence of
Brownian motion increments, the distribution of $B$
is ergodic with respect to the group $(\theta_s)_{s \in \R}$.

Note that replacing the two-sided Brownian motion $B$ by $\theta_s(B)$
changes the random set $\mc^{\mu,\nu}$ into $\mc^{\mu,\nu}-s$.
By identifying $\mc^{\mu,\nu}$ with the random measure
$\sum_{t \in \mc^{\mu,\nu}} \delta_t$, we can view $\mc^{\mu,\nu}$
as a stationary point process.
Hence, for every bounded measurable function $F$ defined on the set of all
integer-or-infinity-valued measures on $\rrf$, we have
\begin{equation}\label{ergodic theorem}
  \eef[F(\mc^{\mu,\nu})]
  = \lim_{t \to +\infty} \frac1t \int_0^t F(\mc^{\mu,\nu}-s) \d s
  \text{ almost surely.}
\end{equation}  
For $t>0$, let $N(t)$ be the number of points of
$\mc^{\mu,\nu}$ in the interval $]0,t]$ and $m := \eef[N(1)]$ the intensity
of the stationary point process $\mc^{\mu,\nu}$.
Since $\mc^{\mu,\nu}$ is almost surely not empty and ergodic, $m>0$. Once
$m<+\infty$ is proved below, the pointwise ergodic theorem gives
\begin{equation}\label{intensity}
  m  = \lim_{t \to +\infty} N(t)/t \text{ almost surely.}
\end{equation} 

\paragraph{The intensity is finite.}

By Korolyuk's theorem (Proposition 3.3.IV in~\cite{Daley - Vere-Jones}),
$$m = \lim_{t \to 0+} \ppf[N(t) \ge 1]/t.$$
Fix $t>0$, and consider the random variables
$$\overline{B^\mu_0} := \sup\{B^\mu_s : s \le 0\},
\quad \overline{B^{-\nu}_t} := \sup\{B^{-\nu}_s : s \ge t\},$$
$$M_t := \max\{B_s : s \in [0,t]\}, \quad
M'_t := \max\{B_s-B_t : s \in [0,t]\}.$$ 
If $\mc^{\mu,\nu} \cap~]0,t]$ contains a point $s$, then
$$M_t + \mu t \ge B_s + \mu s  = B^\mu_s \ge \overline{B^\mu_0},$$
$$M'_t + \nu t \ge B_s - B_t + \nu(t-s) = B^{-\nu}_s - B^{-\nu}_t
\ge \overline{B^{-\nu}_t}-B^{-\nu}_t.$$ 
Hence
$$\ppf[N(t) \ge 1] \le \ppf\big[ M_t + \mu t \ge \overline{B^\mu_0}~;~
M'_t + \nu t \ge \overline{B^{-\nu}_t}-B^{-\nu}_t\big].$$
By Equation~\ref{maximum of a drifted Brownian motion} and by time reversal,
the random variables $\overline{B^\mu_0}$ and $\overline{B^{-\nu}_t}-B^{-\nu}_t$
are exponential with parameters $2\mu$ and $2\nu$ respectively.
Furthermore, the random variables $\overline{B^\mu_0}$, 
$\overline{B^{-\nu}_t}-B^{-\nu}_t$ and the couple $(M_t,M'_t)$ are mutually
independent by independence of Brownian increments.
Hence, by conditioning on $\sigma(M_t,M'_t)$ and using scaling, we get
\begin{eqnarray*}
  \ppf[N(t) \ge 1]
  &\le& \eef\big[ \big(1-e^{-2\mu(M_t+\mu t)}\big)
        \big(1-e^{-2\nu(M'_t+\nu t)}\big) \big] \\
  &=& \eef\big[ \big(1-e^{-2\mu(\sqrt{t}M_1+\mu t)}\big)
      \big(1-e^{-2\nu(\sqrt{t}M'_1+\nu t)}\big) \big].
\end{eqnarray*}
The random variables $M_1$ and $M'_1$ have the same distribution as $|B_1|$
hence are square-integrable. Dividing by $t$ and letting $t$ tend to $0$, 
we may apply the dominated convergence theorem since
\begin{eqnarray*}
  \big(1-e^{-2\mu(\sqrt{t}M_1+\mu t)}\big)\big(1-e^{-2\nu(\sqrt{t}M'_1+\nu t)}\big)
  \!\!\! &\le& \!\!\! 2\mu(\sqrt{t}M_1+\mu t)2\nu(\sqrt{t}M'_1+\nu t) \\
  \!\!\! &\le& \!\!\! 4\mu\nu(M_1+\mu)(M'_1+\nu)t~\text{ for } t \le 1,
\end{eqnarray*}
and this yields $m \le 4\mu\nu\eef[M_1M'_1] < +\infty$.

\paragraph{First description of $\mc^{\mu,\nu} \cap~]0,+\infty[$ involving hitting times.}

Keep the notation $\overline{B^\mu_0} := \sup\{B^\mu_s : s \le 0\}$ and
define the process $(\tau_a)_{a \ge 0}$ by 
$$\tau_{a} :=
\inf \big\{t \ge 0 : B^\mu_t - \overline{B^\mu_0} >a \big\}.$$ 
Then the process $(\tau_{a}-\tau_{0})_{a \ge 0}$ has the same
distribution as the subordinator $(\sigma^\mu_a)_{a \ge 0}$
introduced in subsection~\ref{Hitting times}. 
Hence $(\Delta\tau_{a})_{a \ge 0}$ is a Poisson
point process whose intensity measure is the measure $\Pi_\mu$ with density
$x \mapsto \1_{x>0} e^{-\mu^2x/2}/(\sqrt{2\pi x^3})$.

Observe that 
$$\mc^{\mu,\nu} \subset \mc^{\mu,*} :=
\big\{t \in \rrf : \forall s < t,~B^\mu_s < B^\mu_t\}$$
and 
$$\mc^{\mu,*} \cap~]0,+\infty[~= \{\tau_{a-} : a > 0\}.$$
We now obtain a characterisation of the points of
$\mc^{\mu,\nu} \cap~]0,+\infty[$ among all points of
$\mc^{\mu,*} \cap~]0,+\infty[$. Fix $a>0$. Then 
\begin{eqnarray*}
  \tau_{a-} \in \mc^{\mu,\nu}
  &\iff& \forall t > \tau_{a-},~B^{-\nu}_t < B^{-\nu}_{\tau_{a-}} \\
  &\iff& \left\{
         \begin{array}{l}
           \forall t \in~]\tau_{a-},\tau_{a}],
         ~B^{-\nu}_t < B^{-\nu}_{\tau_{a-}} \\
           \forall b>a,~\forall t \in [\tau_{b-},\tau_{b}],
           ~B^{-\nu}_t < B^{-\nu}_{\tau_{a-}}
           \end{array}\right.
\end{eqnarray*}
When $b>0$ and $t \in [\tau_{b-},\tau_{b}]$, one has
$B^\mu_t \le \overline{B^\mu_0}+b = B^\mu_{\tau_{b-}}$ and
$-(\mu+\nu)t \le -(\mu+\nu)\tau_{b-}$. By addition, 
$$B^{-\nu}_t = B^\mu_t-(\mu+\nu)t \le \overline{B^\mu_0}+b-(\mu+\nu)\tau_{b-}
= B^\mu_{\tau_{b-}}-(\mu+\nu)\tau_{b-} = B^{-\nu}_{\tau_{b-}},$$
and equality holds only when $t=\tau_{b-}$. Thus   
\begin{eqnarray*}
  \tau_{a-} \in \mc^{\mu,\nu}
  &\iff& \forall b>a,~B^{-\nu}_{\tau_{b-}} < B^{-\nu}_{\tau_{a-}} \\
  &\iff& \forall b>a,~b-(\mu+\nu)\tau_{b-} < a-(\mu+\nu)\tau_{a-} \\
  &\iff& \forall b>a,~b-a < (\mu+\nu)(\tau_{b-}-\tau_{a-}). 
\end{eqnarray*}
Set $c := 1/(\mu+\nu)$. Then for all $a>0$,
\begin{equation}\label{condition for being in M}
\tau_{a-} \in \mc^{\mu,\nu} \iff
\forall b>a,\sum_{x \in [a,b[}\Delta\tau_{x} > c(b-a).
\end{equation}
Remark: since $\eef[\tau_1-\tau_0] = 1/\mu > c$, the L\'evy process
$(\tau_{b}-\tau_{0}-cb)_{b \ge 0}$ drifts to $+\infty$, so
$\mc^{\mu,\nu}$ contains $\tau_{a-}$ for some arbitrarily large $a$.  

\paragraph{Description of $\mc^{\mu,\nu} \cap~]0,\tau_M]$ involving backward stopping times.}

Let us extend the process $(\Delta\tau_{a})_{a \ge 0}$
into a Poisson point process $(\Delta\tau_{a})_{a \in \rrf}$ with constant 
intensity $\Pi_\mu$ and extend the process $(\tau_{a})_{a \ge 0}$
accordingly. For all $a \in \rrf$, call $(\cc_a)$ the condition
which appears in the right-hand side of Equation~\ref{condition for being in M}.
Since the L\'evy process $(\tau_{0}-\tau_{-b}-cb)_{b \ge 0}$ drifts
to $+\infty$, condition $(\cc_a)$ holds for some arbitrarily negative $a$.

For every $a \in \rrf$, call $\gc_a$ the completed $\sigma$-field generated
by $(\Delta\tau_{x})_{x \ge a}$. Then $(\gc_a)_{a \in \rrf}$
is a left-continuous backward filtration, and for every $a \in \rrf$, 
the event `condition $(\cc_a)$ holds' is $\gc_a$-measurable.

Given an almost surely finite backward stopping time $A$, i.e. a
random variable $A$ taking values in $[-\infty,+\infty]$ such that
$[A \ge a] \in \gc_a$ for every $a \in \rrf$, the process 
$\sigma$ defined by 
$$\sigma_b := \sum_{y \in ~]0,b]}\Delta\tau_{A-y}
= \sum_{x \in [A-b,A[}\Delta\tau_{x}$$
is an integrable subordinator with L\'evy measure $\Pi_\mu$, 
independent of $\gc_A$. Since $\sigma_b - cb \to +\infty$
almost surely as $b \to +\infty$, the backward stopping time  
$$A' := \sup\Big\{a<A : \sum_{x \in [a,A[}\Delta\tau_{x} > c(A-a)\Big\}$$
is almost surely finite. 
Since $A-A' = \inf\{b>0 :~\sigma_b > cb\}$, 
Proposition~\ref{Lemma 2.6 and Proposition 2.7 of Bertoin} ensures that
almost surely, $A' < A$ and $\Delta\tau_{A'} = \Delta\sigma_{A-A'} >0$ 
and that the least upper bound defining $A'$ is achieved. 
Furthermore, the random variables $A-A'$ and 
$$\tau_{A-}-\tau_{A'-} = \sum_{y \in ~]0,A-A']}\Delta\tau_{A-y} 
= \sigma_{A-A'},$$
are $\gc_{A'}$-measurable, independent of $\gc_A$ and have the same
distribution as the random variables $R$ and $\sigma^\mu_R$ in
Proposition~\ref{Laplace transform of sigma R}.

Moreover, if condition $(\cc_A)$ holds, then $A'$ is the largest $a<A$
such that condition $(\cc_a)$ holds. 
Indeed, on the event $[A'<a<A]$, condition $(\cc_a)$ does not hold since
$$\sum_{x \in [a,A[}\Delta\tau_{x} \le c(A-a),$$
whereas condition $(\cc_{A'})$ holds since for every $b \in~]A',A]$,
  $$\sum_{x \in [A',b[}\Delta\tau_{x}
  = \sum_{x \in [A',A[}\Delta\tau_{x} - \sum_{x \in [b,A[}\Delta\tau_{x} 
  > c(A-A') - c(A-b) = c(b-A'),$$
and for every $b>A$, 
  $$\sum_{x \in [A',b[}\Delta\tau_{x}
  = \sum_{x \in [A',A[}\Delta\tau_{x} + \sum_{x \in [A,b[}\Delta\tau_{x} 
  > c(A-A') + c(b-A) = c(b-A').$$  
  
Given $M \in \nnf$, set 
$$A_{M,0} := \sup\{a \le M : \text{ condition $(\cc_a)$ holds}\}.$$
We show that $A_{M,0}$ is an almost surely finite backward stopping time
and that the supremum is attained. Indeed, the processes
$(\tau_{M+s}-\tau_M)_{s \ge 0}$ and $(\tau_M-\tau_{M-r-})_{r \ge 0}$ are
independent and are non-trivial integrable subordinators with zero drift
and no killing. Define the processes 
$(X_s)_{s \ge 0}$ and $(Y_r)_{r \ge 0}$ by
$$X_s:=\tau_{M+s}-\tau_M-cs \text{ and } Y_r:=\tau_M-\tau_{M-r-}-cr.$$
Set 
$$I := \inf\{X_s : s>0\} \text{ and } \rho :=\inf\{r \ge 0 : Y_r>-I\}.$$
By Proposition~\ref{Lemma 2.6 and Proposition 2.7 of Bertoin},
$X_r \sim -cr$ and $Y_r \sim -cr$ almost surely as $r \to 0$.
Since $\eef[X_1] = \eef[Y_1] = 1/\mu - c > 0$, the processes $X$ and $Y$
tend to $+\infty$ almost surely. Hence $-\infty < I < 0$ and
$0 < \rho < +\infty$ almost surely. By construction, the
right-continuous process $X$ and the random variable $I$ are
$\gc_M$-measurable, while the right-continuous process $Y$
is adapted to the right-continuous filtration $(\gc_{M-r})_{r \ge 0}$.  
Hence, $\rho$, the entrance time of the process $Y$ in $]-I,+\infty[$,
is a stopping time in the filtration $(\gc_{M-r})_{r \ge 0}$.

Moreover, this first upward passage occurs by a jump, so
$Y_{\rho}>-I$, so the infimum defining $\rho$ is attained.
For every $s>0$,
$$\tau_{M+s-}-\tau_{M-\rho-}-c(s+\rho) = X_{s-}+Y_{\rho} > X_{s-}-I \ge 0,$$
and for every $r \in [0,\rho[$, $Y_r \le -I$, so 
$$\tau_{M-r-}-\tau_{M-\rho-}-c(\rho-r)=Y_{\rho}-Y_r>0.$$
Hence condition $(\cc_{M-\rho})$ holds.

Furthermore, the negative linear drift, the absence of negative jumps and
the limit $X_s \to +\infty$ as $s \to +\infty$ ensure that the infimum
$I := \inf\{X_s : s>0\}$ is attained as $X_{s_*-}$ for some $s_*>0$.
Thus condition $(\cc_{M-r})$ fails for $r<\rho$, since
$$\tau_{M+s_*-}-\tau_{M-r-}-c(s_*+r) = X_{s_*-}+Y_r = I+Y_r\le 0.$$
Consequently $A_{M,0}=M-\rho$, the supremum defining $A_{M,0}$ is attained
and $A_{M,0}$ is a backward stopping time.

Starting from $A_{M,0}$ and iterating the 
construction providing $A'$ from $A$ yields a sequence of backward 
stopping times $A_{M,0} > A_{M,1} > A_{M,2} > \ldots$ going to $-\infty$.
Set $T_{M,n} := \tau_{A_{M,n}-}$ for all $n \ge 0$. By construction,
since $\mc^{\mu,\nu} \cap~]0,\tau_0]$ is empty, 
$$\mc^{\mu,\nu} \cap~]0,\tau_M]  = \mc^{\mu,\nu} \cap~]\tau_0,\tau_M]
= \{T_{M,n} : n \ge 0 \text{ such that } A_{M,n}>0\}.$$ 
Moreover, the random variables $(D_{M,n})_{n \ge 1}$ defined by
$D_{M,n} := T_{M,n-1}-T_{M,n}$ are independent copies of the random variable
$\sigma^\mu_R$ of Proposition~\ref{Laplace transform of sigma R}.

\paragraph{Proof of the inclusion $\mc^{\mu,\nu} \subset  \mc.$}
Thus each time in $\mc^{\mu,\nu} \cap~]0,\tau_M]$ is 
the beginning of an excursion of the process 
$(B^\mu_t-B^\mu_{\tau_0})_{t \ge \tau_0}$ below its current maximum. 
By Lemma~\ref{right derivative}, almost  surely, 
for every $t \in \mc^{\mu,\nu} \cap~]0,\tau_M]$,
$(B^\mu_{t+h}-B^\mu_t)/h \to -\infty$ as $h \to 0+$, so $D^+B_t = -\infty$.
Letting $M$ go to $+\infty$ and using stationarity,
we extend this property to all $t \in \mc^{\mu,\nu}$.
Since $-\mc^{\mu,\nu}$ has the same distribution as $\mc^{\nu,\mu}$, 
we recover the almost sure inclusion
$$\mc^{\mu,\nu} \subset \{t \in \rrf : D_-B_t = +\infty \text{ and }
D^+B_t = -\infty\} \subset \mc.$$  

\paragraph{Computation of the distribution.}

It is sufficient to compute the joint distribution of
$\Delta S_{-d},\ldots,\Delta S_d,S_0/\Delta S_0$ for any integer $d \ge 1$. 
Given a non-negative bounded Borel function
$h : (\rrf_+^*)^{2d+1} \times [0,1] \to \rrf$, 
we want to compute the expectation of the random variable 
$$H_0 := h(\Delta S_{-d},\ldots,\Delta S_d,S_0/\Delta S_0).$$ 
For every $s>0$, call $\cdots < S_{s,-2} < S_{s,-1} < S_{s,0} < S_{s,1} < \ldots$
the elements of $\mc^{\mu,\nu}$ numbered so that $S_{s,-1} \le s < S_{s,0}$, and
set $$H_s := h(\Delta S_{s,-d},\ldots,\Delta S_{s,d},(S_{s,0}-s)/\Delta S_{s,0}).$$
Then Equation~(\ref{ergodic theorem}) yields 
$$\eef[H_0] = \lim_{t \to +\infty} \frac1t \int_0^t H_s \d s
\text{ almost surely.}$$
For $M \in \nnf$, set
$N_M := N(\tau_M)-1 = \max\{n \in \zzf : S_n \le \tau_M\}$.
Thanks to Equation~\ref{intensity}, $N_M/M \to m/\mu$
almost surely as $M \to +\infty$, since
$\tau_M/M \to \eef[\tau_1-\tau_0] = 1/\mu$ almost surely.
Thus, $N_M$ and $S_{N_M}$ go to $+\infty$ as $M$ goes to $+\infty$ and 
\begin{equation}\label{time average}
\eef[H_0] 
= \lim_{M \to +\infty} \frac1{S_{N_M-d}-S_d} \int_{S_d}^{S_{N_M-d}} H_s \d s
\text{ almost surely.}
\end{equation}
We now compute this limit in another way. Observe that for every $n \in \nnf$,
$$N_M=n \iff S_n \le \tau_M < S_{n+1} \implies
\big(\forall k \in [0,n],~T_{M,k} = S_{n-k}\big).$$
Given an integer $k$ such that $d+1 \le k \le N_M-d$, we have on the event 
$[T_{M,k} \le s < T_{M,k-1}]$,
$$H_s = h\Big(D_{M,k+d},\ldots,D_{M,k-d},\frac{T_{M,k-1}-s}{D_{M,k}}\Big).$$
Thus, on the event $[N_M \ge 2d+1]$, 
$$S_{N_M-d}-S_d = T_{M,d}-T_{M,N_M-d} = \sum_{k=d+1}^{N_M-d}D_{M,k}$$
and 
\begin{eqnarray*}
  \int_{S_d}^{S_{N_M-d}} H_s \d s 
  &=& \int_{T_{M,N_M-d}}^{T_{M,d}} H_s  \d s \\
  &=& \sum_{k=d+1}^{N_M-d}\int_{T_{M,k}}^{T_{M,k-1}}
      h\Big(D_{M,k+d},\ldots,D_{M,k-d},\frac{T_{M,k-1}-s}{D_{M,k}}\Big)  \d s \\
  &=& \sum_{k=d+1}^{N_M-d} D_{M,k} \int_0^1 h(D_{M,k+d},\ldots,D_{M,k-d},u) \d u,
\end{eqnarray*}
by the change of variable $s = T_{M,k-1}-D_{M,k}u$. 

For a fixed $M \in \nnf$, the strong law of large numbers yields 
$$\frac{1}{n-2d} \sum_{k=d+1}^{n-d}D_{M,k}
\underset{n \to +\infty}\longrightarrow \eef[D_{M,1}] = \eef[D_{1,1}].$$
$$\frac{1}{n-2d} \sum_{k=d+1}^{n-d}D_{M,k}
\int_0^1 h(D_{M,k+d},\ldots,D_{M,k-d},u) \d u
\underset{n \to +\infty}\longrightarrow E(h),$$
where
\begin{eqnarray*}
  E(h)
  &:=& \eef\Big[D_{M,d+1} \int_0^1 h(D_{M,2d+1},\ldots,D_{M,1},u) \d u\Big] \\
  &=& \eef\Big[D_{1,d+1} \int_0^1 h(D_{1,2d+1},\ldots,D_{1,1},u) \d u\Big].
\end{eqnarray*}      
We claim that, as $M \to +\infty$, the quantities 
\begin{equation}\label{quantities}
\frac1{N_M-2d}(S_{N_M-d}-S_d) \text{ and }\frac1{N_M-2d} \int_{S_d}^{S_{N_M-d}} H_s \d s
\end{equation}
converge almost surely to $\eef[D_{1,d+1}]$ and $E(h)$, respectively.
Comparing with Equation~\ref{time average}, we get 
$$\eef[H_0] = \frac{1}{\eef[D_{M,d+1}]}
\eef\Big[D_{M,d+1} \int_0^1 h(D_{M,2d+1},\ldots,D_{M,1},u) \d u\Big],$$
which yields the desired conclusion. 

The convergences of the quantities in Equation~\ref{quantities}
follow from the following observations:  
\begin{itemize}
\item Almost surely, $(N_M-2d)/M \to m/\mu$ as $M \to +\infty$.
  Given $\ep \in~]0,m/\mu[$, we have
  $\lceil (m/\mu-\ep)M \rceil \le N_M-2d \le \lfloor (m/\mu+\ep)M \rfloor$
  for all sufficiently large $M$. As $D_{M,k}$ and $h$ are non-negative,
  the unnormalised sums in Equation~\ref{quantities} can be sandwiched
  between sums with deterministic upper indices
  $\lceil (m/\mu-\ep)M+2d \rceil$ and $\lfloor (m/\mu+\ep)M \rfloor+2d$.   
\item The random variables $D_{M,1}$ have exponential moments since their
  Laplace transform, given by Proposition~\ref{Laplace transform of sigma R},
  is analytic near the origin. Since $h$ is bounded,
  large-deviation inequalities hold: the probabilities
  $$\ppf\Big[\Big|\frac{1}{n-2d} \sum_{k=d+1}^{n-d}D_{M,k}
  - \eef[D_{M,1}]\Big| > \ep \Big],$$
  $$\ppf\Big[\Big|\frac{1}{n-2d} \sum_{k=d+1}^{n-d}D_{M,k}
  \int_0^1 h(D_{M,k+d},\ldots,D_{M,k-d},u) \d u - E(h)\Big| > \ep \Big]$$
  decay exponentially as $n \to +\infty$. For the latter, we have to
  split the sum into $2d+1$ sums according to the remainder of $k$
  modulo $2d+1$, to obtain sums of i.i.d. random variables and apply
  Cram\'er--Chernoff inequalities.
\item The bounds do not depend on $M$, since the distribution of the sequence
  $(D_{M,k})_{k \ge 1}$ does not. Substituting either
  $n = \lceil (m/\mu-\ep)M \rceil+2d$ or $n = \lfloor (m/\mu+\ep)M \rfloor+2d$
  thus gives summable error probabilities as $M$ varies over the positive
  integers. The Borel--Cantelli lemma applies. 
\item Putting things together, we get for all large enough $M$
$$(m/\mu-\ep)M \times (\eef[D_{1,1}]-\ep) \le S_{N_M-d}-S_d \le (m/\mu+\ep)M \times (\eef[D_{1,1}]+\ep),$$
$$(m/\mu-\ep)M \times (E(h)-\ep) \le \int_{S_d}^{S_{N_M-d}} H_s \d s \le (m/\mu+\ep)M \times (E(h)+\ep).$$
\end{itemize}
This completes the proof.

\subsection{Proof of Proposition~\ref{Tail distribution of T2-T1}}

The function $G_\mu : \rrf \to \rrf$ defined by
$$G_\mu(x) := \1_{x>0}\Pi_\mu(]x,+\infty[)
= \1_{x>0} \int_x^\infty \frac{e^{-\mu^2y/2}}{\sqrt{2\pi y^3}} \d y$$
is integrable since for all $x>0$,
$$0 \le G_\mu(x) \le 2 \times \1_{x>0} \frac{e^{-\mu^2x/2}}{\sqrt{2\pi x}}.$$
Hence the convolution $G_\mu*G_\nu$ makes sense in $L^1(\rrf)$.
Furthermore, integration by parts and Equation~(\ref{Levy measure}) yield
for every $\lambda \ge 0$,
$$\int_0^\infty \lambda e^{-\lambda x} G_\mu(x) \d x
= \int_0^\infty (1-e^{-\lambda x}) \frac{e^{-\mu^2x/2}}{\sqrt{2\pi x^3}}\d x
= \sqrt{\mu^2+2\lambda} - \mu.$$ 
Therefore, by Theorem~\ref{Distribution of the durations} and
Tonelli's theorem,
\begin{eqnarray*}
  \int_0^\infty (G_\mu * G_\nu)(s) e^{-\lambda s} \d s
  &=& \frac{(\sqrt{\mu^2+2\lambda} - \mu)(\sqrt{\nu^2+2\lambda} - \nu)}
      {\lambda^2} \\
  &=& 2~\eef\Big[\frac{1-e^{-\lambda(S_1-S_0)}}{\lambda}\Big] \\
  &=& 2 \int_0^\infty \ppf[S_1-S_0 > s] e^{-\lambda s} \d s.
\end{eqnarray*}
By injectivity of the Laplace transform, 
$(G_\mu * G_\nu)(s) = 2\ppf[S_1-S_0 > s]$ for almost every $s>0$.
The tail distribution function of $S_1-S_0$ is a right-continuous function.  
Hence, to remove the restriction `almost', it suffices to prove that
the function $G_\mu*G_\nu$ is continuous on $]0,+\infty[$.

Given $s>0$, the changes of variables $x=st$, $y=su$, $z=sv$ yield
\begin{eqnarray*}
  (G_\mu * G_\nu)(s)
  &=& \int_0^s G_\mu(x) G_\nu(s-x)~\d x \\
  &=& \int_0^1
      \Big(\int_{st}^\infty \frac{e^{-\mu^2y/2}}{\sqrt{2\pi y^3}}~\d y \Big)
      \Big(\int_{s(1-t)}^\infty \frac{e^{-\nu^2z/2}}{\sqrt{2\pi z^3}}\d z \Big)
      s~\d t \\
  &=& \int_0^1
      \Big(\int_{t}^\infty \frac{e^{-\mu^2su/2}}{\sqrt{2\pi (su)^3}} s~\d u \Big)
      \Big(\int_{1-t}^\infty \frac{e^{-\nu^2sv/2}}{\sqrt{2\pi (sv)^3}} s~\d v
      \Big) s~\d t \\
  &=& \iiint_{]0,1[ \times (\rrf_+^*)^2}
      1_{t<u}1_{1-t<v} \frac{e^{-(\mu^2 u + \nu^2 v)s/2}}{2\pi(uv)^{3/2}} 
      ~\d t \d u \d v.\\
\end{eqnarray*}
The integrand is a non-negative function. It decreases (strictly) with
regard to $s$
and depends continuously on $s$. Its limit as $s \to 0+$ is the integrable
function $(t,u,v) \mapsto (2\pi)^{-1} 1_{t<u}1_{1-t<v} (uv)^{-3/2}$. Hence
the dominated convergence theorem applies and
$$
  (G_\mu * G_\nu)(s) \underset{s \to 0+}\longrightarrow
  \iiint_{]0,1[ \times (\rrf_+^*)^2}
  \frac{1_{t<u}1_{1-t<v}}{2\pi u^{3/2}v^{3/2}} \d t \d u \d v
  = \int_0^1 \frac{2}{\pi \sqrt{t(1-t)}} \d t = 2.
$$
Hence the equality $(G_\mu * G_\nu)(s) = 2~\ppf[S_1-S_0 > s]$ holds for all
$s>0$, and the tail distribution function of $S_1-S_0$ is (strictly)
decreasing on $\rrf_+$ and continuous on $\rrf$.
The proof is complete.

\section{Proof of Theorem~\ref{Laplace transform of successive hitting times} and Corollary~\ref{Doob's formula}}


Call $\fc$ the completed natural filtration of $W$ and $D_1$, $D_2$
the half-lines in $\rrf_+ \times \rrf$ with equations 
$x=-a_1-\mu_1t$ and $x=a_2+\mu_2t$. Observe that 
$\sigma_{2,0} = \sigma^{-\mu_2}_{a_2}$ whereas $\sigma_{1,0}$ is the
analogue of $\sigma^{-\mu_1}_{a_1}$ for the Brownian motion $-W$. 
Equation~(\ref{Laplace transform of hitting time by a drifted Brownian motion})
and symmetry of Brownian motion yield, for every $\lambda>0$, 
\begin{equation}
  \label{definition of gi}
  \eef[e^{-\lambda \sigma_{i,0}}] =  e^{-g_i(\lambda)a_i} \text{ where }
  g_i(\lambda) := \mu_i+\sqrt{\mu_i^2+2\lambda}.
\end{equation}
For $n \ge 1$, on the event $[\sigma_{1,n-1}<+\infty]$, the difference
$\sigma_{1,n}-\sigma_{1,n-1}$ can be viewed as the hitting time of $D_2$
from the point $(\sigma_{1,n-1},-a_1-\mu_1\sigma_{1,n-1})$ if $n$ is odd,
and as the hitting time of $D_1$ from the point
$(\sigma_{1,n-1},a_2+\mu_2\sigma_{1,n-1})$ if $n$ is even.
A similar interpretation holds $\sigma_{2,n}-\sigma_{2,n-1}$
on the event $[\sigma_{2,n-1}<+\infty]$. 
The strong Markov property at time $\sigma_{i,n-1}$, symmetry of
Brownian motion and
Equation~(\ref{Laplace transform of hitting time by a drifted Brownian motion})
yield, on the event $[\sigma_{i,n-1}<+\infty]$,
\begin{eqnarray*}
  \eef[e^{-\lambda\sigma_{i,n}}|\fc_{\sigma_{i,n-1}}]
  &=& e^{-\lambda\sigma_{i,n-1}} \times 
    e^{-g_{i,n}(\lambda)\big(a_1+a_2+(\mu_1+\mu_2)\sigma_{i,n-1}\big)} \\
  &=& e^{-g_{i,n}(\lambda)(a_1+a_2)}
             e^{-\big(\lambda+g_{i,n}(\lambda)(\mu_1+\mu_2)\big)\sigma_{i,n-1}}
\end{eqnarray*}
On the event $[\sigma_{i,n-1}=+\infty]$, we have
$\eef[e^{-\lambda\sigma_{i,n}}|\fc_{\sigma_{i,n-1}}] = 0$ since
$\sigma_{i,n} = +\infty$. Thus, taking expectations, we get
$$\eef[e^{-\lambda\sigma_{i,n}}]
= e^{-g_{i,n}(\lambda)(a_1+a_2)} \times
\eef\big[e^{-\big(\lambda+g_{i,n}(\lambda)(\mu_1+\mu_2)\big)\sigma_{i,n-1}}\big].$$
Setting $\Lambda_{i,n}(\lambda) := -\ln \eef[e^{-\lambda\sigma_{i,n}}]$,
we get
\begin{equation}\label{recursion formula for Laplace exponents}
  \Lambda_{i,n}(\lambda)
  = g_{i,n}(\lambda)(a_1+a_2)
  + \Lambda_{i,n-1}\big(\lambda+g_{i,n}(\lambda)(\mu_1+\mu_2)\big).
\end{equation}
Since $\Lambda_{i,0}(\lambda) = g_i(\lambda)a_i$ with 
$g_i(\lambda) := \mu_i+\sqrt{\mu_i^2+2\lambda}$, we might expect more and more
complex expressions 
as $n$ increases. Fortunately, the identity
\begin{eqnarray*}
\mu_i^2 + 2\big(\lambda+(\mu_1+\mu_2)g_j(\lambda)\big)
  &=& \mu_i^2 + 2\lambda + 2(\mu_i+\mu_j)(\mu_j + \sqrt{\mu_j^2+2\lambda}) \\
  &=& \mu_i^2 + \mu_j^2 + (\mu_j^2+2\lambda) + 2\mu_i\mu_j \\
  & & + 2\mu_i\sqrt{\mu_j^2+2\lambda} + 2\mu_j\sqrt{\mu_j^2+2\lambda} \\
  &=& \Big(\mu_i+\mu_j+ \sqrt{\mu_j^2+2\lambda}\Big)^2 \\
  &=& \big(\mu_i + g_j(\lambda)\big)^2
\end{eqnarray*}
yields the miraculous simplification
\begin{equation}\label{miraculous identity}
  g_i\big(\lambda+(\mu_1+\mu_2)g_j(\lambda)\big)
  = 2\mu_i + g_j(\lambda).
\end{equation}
Observe also that for every $k \ge 0$,
\begin{equation}\label{recursion for A}
  A_{i,2k}+a_1+a_2 = A_{i,2k+1}, \quad A_{i,2k+1}+a_1+a_2 = A_{i,2k+2},
\end{equation}
\begin{equation}\label{recursion for kA}
  kA_{i,k-1} + A_{i,2k} = (k+1)A_{i,k}, 
  \quad kA_{i,k} + A_{i,2k+1} = (k+1)A_{i,k+1}.
\end{equation}
With the help of Equations~(\ref{recursion formula for Laplace exponents})
,~(\ref{miraculous identity}),~(\ref{recursion for A}) and
(\ref{recursion for kA}), we prove by induction that for every $k \ge 0$,
\begin{eqnarray*}
    \Lambda_{i,2k}(\lambda)
    &=& 2\mu_ikA_{i,k-1} + 2\mu_jkA_{i,k} + g_i(\lambda)A_{i,2k}, \\
    \Lambda_{i,2k+1}(\lambda)
    &=& 2\mu_i(k+1)A_{i,k} + 2\mu_jkA_{i,k} + g_j(\lambda)A_{i,2k+1}.
\end{eqnarray*}
The formula for $\Lambda_{i,2k}(\lambda)$ is valid if $k=0$, since
$\Lambda_{i,0}(\lambda) = g_i(\lambda)a_i$.

Fix $k \ge 0$. Assume that the formula for $\Lambda_{i,2k}(\lambda)$ holds
for every $\lambda>0$. Then
\begin{eqnarray*}
  \Lambda_{i,2k+1}(\lambda)
  &=& \Lambda_{i,2k}\big(\lambda+(\mu_1+\mu_2)g_j(\lambda)\big)
      + g_j(\lambda)(a_1+a_2) \\
  &=& 2\mu_ikA_{i,k-1} + 2\mu_jkA_{i,k} \\
  & & \quad + g_i(\lambda+(\mu_1+\mu_2)g_j(\lambda))A_{i,2k}
      + g_j(\lambda)(a_1+a_2) \\
  &=& 2\mu_ikA_{i,k-1} + 2\mu_jkA_{i,k} \\
  & & \quad + (2\mu_i+g_j(\lambda))A_{i,2k} + g_j(\lambda)(a_1+a_2) \\
  &=& 2\mu_i(k+1)A_{i,k} + 2\mu_jkA_{i,k} + g_j(\lambda)A_{i,2k+1} \\
  \Lambda_{i,2k+2}(\lambda) 
  &=& \Lambda_{i,2k+1}\big(\lambda+(\mu_1+\mu_2)g_i(\lambda)\big)
      + g_i(\lambda)(a_1+a_2) \\
  &=& 2\mu_i(k+1)A_{i,k} + 2\mu_jkA_{i,k} \\
  & & \quad + g_j\big(\lambda+(\mu_1+\mu_2)g_i(\lambda)\big)A_{i,2k+1}
      + g_i(\lambda)(a_1+a_2) \\
  &=& 2\mu_i(k+1)A_{i,k} + 2\mu_jkA_{i,k} \\
  & & \quad + (2\mu_j+g_i(\lambda))A_{i,2k+1} + g_i(\lambda)(a_1+a_2) \\
  &=& 2\mu_i(k+1)A_{i,k} + 2\mu_j(k+1)A_{i,k+1} + g_i(\lambda)A_{i,2k+2}.
\end{eqnarray*}
This completes the induction and the proof of
Theorem~\ref{Laplace transform of successive hitting times}.

We now prove Corollary~\ref{Doob's formula}. 
Since $e^{-\Lambda_{i,n}(\lambda)} = \eef[e^{-\lambda\sigma_{i,n}}] \to
\ppf[\sigma_{i,n}<+\infty]$ and $g_i(\lambda) \to \mu_i+|\mu_i| = 2(\mu_i)_+$
as $\lambda \to 0+$, we obtain that for every $k \ge 0$,
\begin{eqnarray*}
  \ppf[\sigma_{i,2k}<+\infty] 
  &=& \exp(-2\mu_ikA_{i,k-1} - 2\mu_jkA_{i,k}-2(\mu_i)_+A_{i,2k}), \\
  \ppf[\sigma_{i,2k+1}<+\infty] 
  &=& \exp(-2\mu_i(k+1)A_{i,k} - 2\mu_jkA_{i,k}-2(\mu_j)_+A_{i,2k+1}).
\end{eqnarray*}     
The assumption $a_1+a_2>0$ yields $A_{i,n} \to +\infty$ as $n \to +\infty$.
If $\mu_1>0$ or $\mu_2>0$, we derive $p_{i,n} \to 0$ as $n \to +\infty$.
The assumptions $a_1+a_2>0$ and $\mu_1+\mu_2 \ge 0$ ensure
that for all $t \ge 0$,
$$a_2 + \mu_2t -(-a_1 - \mu_1 t) \ge a_1+a_2 > 0.$$
Therefore, the event $[\sigma_{1,0} = \sigma_{2,0} <+\infty]$ is
impossible and for all $i \in \{1,2\}$, $\sigma_{i,n} \to +\infty$ as
$n \to +\infty$, since continuous paths cannot alternate infinitely
many times between the two separated lines within a finite time.

Consider any bounded Borel function $h$ on $[0,+\infty]$.
Then, on the event $[\sigma_{1,0}<\sigma_{2,0}]$,
\begin{eqnarray*}
\sum_{k=0}^n (-1)^k (h(\sigma_{1,k})+h(\sigma_{2,k}))
&=& \sum_{k=0}^n (-1)^k (h(\sigma_{1,k})+h(\sigma_{1,k+1})) \\
&=& h(\sigma_{1,0}) + (-1)^nh(\sigma_{1,n+1}).
\end{eqnarray*}
A similar formula holds on the event $[\sigma_{2,0}<\sigma_{1,0}]$.

If $h(t) \to h(+\infty) = 0$ as $t \to +\infty$, then
$\eef[h(\sigma_{j,n+1})] \to 0$ as $n \to +\infty$ for all $j \in \{1,2\}$, so
\begin{equation}\label{law of sigma}
\sum_{k=0}^\infty (-1)^k \big(\eef[h(\sigma_{1,k})]+\eef[h(\sigma_{2,k})]\big)
= \eef[h(\sigma)].
\end{equation}
Hence, we deduce the distribution of $\sigma$ from the distribution of
the random variables $\sigma_{i,n}$, given by
Theorem~\ref{Laplace transform of successive hitting times}.
Taking $h : t \mapsto e^{-\lambda t}$ for $\lambda>0$, we obtain
the Laplace transform of $\sigma$. Taking $h = \1_{[0,T]}$ for a fixed
finite time $T$, we obtain the distribution function of $\sigma$.

Under the additional assumption that $\mu_1>0$ or $\mu_2>0$, we know that 
almost surely, $\sigma_{1,n} = \sigma_{2,n} = +\infty$ for all large enough
$n$, since $W_t/t \to 0$ as $t \to +\infty$. Thus, Equation~\ref{law of sigma}
still applies to the function $h = \1_{[0,+\infty[}$, which vanishes at $+\infty$
although its limit at $+\infty$ equals $1$. Since $E^c = [\sigma < +\infty]$,
the proof of Corollary~\ref{Doob's formula} is complete.

\paragraph{AI disclosure.} I obtained the results and wrote the article myself.
However, I submitted the article to ChatGPT-6 for verification; it flagged
some missing references, corrected an error at the end of the proof of
Theorem~1, and suggested using the pointwise ergodic theorem rather
than the renewal theorem. This idea did not directly lead to the result,
and I wrote the proof myself. While I was making the final
corrections, ChatGPT-6 also drew my
attention to several references I had not found using the usual search
engines, particularly \cite{Abramson - Evans} and \cite{Evans - Ouaki}.



\end{document}